\documentclass[11pt]{article}
\usepackage[margin=1.1in]{geometry}
\usepackage[T1]{fontenc}
\usepackage{lmodern,amsmath,amssymb,amsthm,mathtools,microtype}
\usepackage[hidelinks]{hyperref}
\usepackage{booktabs,needspace}
\newtheorem{theorem}{Theorem}[section]
\newtheorem{lemma}[theorem]{Lemma}
\newtheorem{proposition}[theorem]{Proposition}
\newtheorem{corollary}[theorem]{Corollary}
\newcommand{\Lip}{\operatorname{Lip}}
\newcommand{\Sym}{\operatorname{Sym}}
\newcommand{\E}{\mathbb E}
\newcommand{\R}{\mathbb R}
\newcommand{\Prob}{\mathbb P}
\title{Optimal oracle complexity of superfast convex methods}
\author{Yuriy Dorn\thanks{MSU AI Institute, Lomonosov Moscow State University, Moscow, Russia
(\texttt{dornyv@my.msu.ru}).}}
\date{}
\begin{document}
\maketitle

\begin{abstract}
We study convex minimization with the initial distance bound and target error normalized to one. For an integer $p\ge2$, let $a\ge0$ bound the Lipschitz constant of the $p$th derivative and let $b>2$ bound the Hessian norm near the starting point. If each query returns the value and derivatives through order $p$, the optimal number of rounds is proportional to
\[
 \max\{1,\min\{\sqrt b,a^{2/(3p+1)}\}\},
\]
with constants depending only on $p$. This estimate holds for randomized methods even when the number of simultaneous queries per round grows subexponentially with the dimension $d$. When $a=b=t$, the optimal number of second-order queries grows as $t^{1/5}$ for every $p\ge3$. This matches the optimal rate for $p=3$ and gives a polynomial loss for $p\ge4$. The second-order method uses extrapolation to reduce the total cost of solving its auxiliary problems.
\end{abstract}



\section{Introduction}

For convex functions with a Lipschitz third derivative, Nesterov's superfast second-order methods \cite{superfast} approximate a third-order step using gradients and Hessians. Each step requires the solution of an auxiliary optimization problem. As the tolerance decreases, the number of evaluations needed to solve this problem may grow.

We give conditions under which the total number of evaluations, including those in the auxiliary problems, has the same order as for an optimal third-order method. For functions with a Lipschitz derivative of order four or higher, we quantify the additional cost of using only gradients and Hessians.

We vary the order of smoothness and the highest order of the available derivatives independently. We also impose a local bound on the Hessian norm. Adding a convex quadratic can increase this norm arbitrarily while leaving the Lipschitz constant of every derivative of order at least two unchanged.

\Needspace{8\baselineskip}
\subsection{Problem and notation}
Let $d\ge1$ and $p\ge2$ be integers. In $\R^d$ we use the Euclidean inner product $\langle\cdot,\cdot\rangle$ and norm $\|\cdot\|$. Write $B(x,r)$ for the closed ball of radius $r$ centered at $x$. Let $f:\R^d\to\R$ be convex and $p$ times continuously differentiable. Given a starting point $x_0$, a radius $R>0$ and an accuracy $\varepsilon>0$, suppose that a global minimizer $x^\star$ belongs to $B(x_0,R)$. Our aim is to find $y$ whose objective gap satisfies
\[
 f(y)-f^\star\le\varepsilon,\qquad f^\star=f(x^\star).
\]

Denote the derivative of order $j$ by $D^jf$, with $D^0f=f$. We identify $Df(x)$ with the gradient $\nabla f(x)$ and $D^2f(x)$ with the Hessian. For a $j$-linear form $A$, $A[h^j]$ denotes its value on $j$ copies of $h$. We use the operator norm
\[
 \|A\|_{\rm op}=\sup_{\|u_1\|,\ldots,\|u_j\|\le1}|A[u_1,\ldots,u_j]|,
\]
also written $\|A\|$ when the meaning is clear. For a map $G$ between normed spaces, $\Lip(G)$ is the least global Lipschitz constant. The given bounds $L_p,M\ge0$ satisfy
\[
 \Lip(D^pf)\le L_p,\qquad
 M_R(f):=\sup_{u\in B(x_0,5R)}\|D^2f(u)\|\le M .
\]
We call $M_R(f)$ the local curvature of $f$. When curvature is unrestricted, only the bound on $\Lip(D^pf)$ is imposed.

The change of variables $u\mapsto f(x_0+Ru)/\varepsilon$ multiplies the derivative of order $j$ by $R^j/\varepsilon$. Thus the normalized smoothness and curvature bounds are
\begin{equation}\label{normal}
 a=L_pR^{p+1}/\varepsilon,\qquad b=MR^2/\varepsilon .
\end{equation}
We use $f$ for the normalized objective and take $x_0=0$ and $R=\varepsilon=1$ throughout the analysis. We say that $y$ attains unit error if $f(y)-f^\star\le1$.

For symmetric operators $U,V$, write $U\preceq V$ or $V\succeq U$ if $V-U$ is positive semidefinite. Let $I$ denote the identity. We denote the linear span of a set $S$ by $\operatorname{span}S$. We write $\operatorname{proj}_D$ for Euclidean projection onto a nonempty closed convex set $D$ and $\Pi_V$ for orthogonal projection onto a subspace $V$.

\subsection{Oracle and complexity}
Fix an integer $q$ with $1\le q\le p$. An order-$q$ query at $x\in\R^d$ returns $(D^jf(x))_{j=0}^q$ exactly. We refer to the oracle of order $p$ as the full-order oracle and to the oracle of order two as the Hessian oracle. Each call counts as one query. Computations between queries are free. The method may query and return points anywhere in $\R^d$.

The history consists of the previous query points and the corresponding replies. A deterministic method chooses its next query or output as a function of this history. A randomized method also uses a random seed independent of $f$. Its decisions are Borel measurable functions of the seed and the history, defined on all finite histories. We write $\Prob$ and $\E$ for probability and expectation. For a fixed objective they refer to the seed unless another source of randomness is specified. We denote the complement of an event $A$ by $A^c$.

We consider three error criteria. A deterministic method must attain $f(y)-f^\star\le1$. For a randomized method we prescribe a success probability $\sigma\in(0,1]$ or bound the mean error. The respective requirements are
\[
 \Prob\{f(y)-f^\star\le1\}\ge\sigma
 \qquad\text{or}\qquad
 \E[f(y)-f^\star]\le1 .
\]
Each guarantee must hold for every admissible $f$. For each criterion separately, $Q_{p,q}(a,b)$ denotes the smallest query budget that suffices in every finite dimension. The budget bounds the number of calls on every run. The method may depend on $d$ and on the given parameters. The estimates below are uniform in $\sigma$.

In the parallel model the batch size $K(d)$ is a positive integer. In each round the method chooses at most $K(d)$ points before receiving any of the replies for that round. The round complexity is the least uniform bound on the number of rounds under the chosen error criterion. Growth conditions on $K(d)$ refer to $d\to\infty$ with the problem parameters fixed.

Logarithms are natural unless a base is specified. We denote the floor and ceiling of $u$ by $\lfloor u\rfloor$ and $\lceil u\rceil$. The letters $c,C$ denote positive absolute constants whose values may change from one estimate to the next. For positive $v$, the notation $u=O(v)$ means that $|u|/v$ is bounded, $u=\Theta(v)$ means that $u/v$ is bounded above and below by positive constants, and $u=o(v)$ means that $u/v$ tends to zero. Subscripts indicate the parameters on which the constants may depend.

\subsection{Main results}
Taylor's formula at $x^\star$ gives $f(0)-f^\star\le b/2$. For $b\le2$ the method can therefore return the starting point without making a query.

\begin{theorem}[Full derivative information]\label{full}
For $p\ge2$, $a\ge0$ and $b>2$,
\begin{equation}\label{eq:full}
 Q_{p,p}(a,b)=\Theta_p\!\left(\max\{1,\min\{\sqrt b,a^{2/(3p+1)}\}\}\right).
\end{equation}
For all three criteria, \eqref{eq:full} also gives the round complexity when $\log K(d)=o(d)$. With unrestricted curvature, both the sequential query complexity and the round complexity under this condition are $\Theta_p(1+a^{2/(3p+1)})$.
\end{theorem}

The lower bound admits an explicit dimension estimate for polynomial batch sizes. Fix an integer $T\ge1$, a number $0<\delta<1$ and an exponent $\kappa\ge0$. If $K(d)\le d^\kappa$, the construction in Proposition~\ref{hard} requires only
\[
 d=O_\kappa\big((T+1)^3\log(2(T+1)/\delta)\big)
\]
dimensions. For the smoothness and curvature bounds in that proposition, every randomized method using at most $T$ rounds fails with probability at least $1-\delta$ on some admissible function.

For the Hessian oracle, the role of curvature depends on $p$. At $p=3$ the cost of reducing the initial error can grow with $b$ even for fixed $a$. For $p\ge4$ we also use the curvature bound to estimate the Lipschitz constant of the third derivative on a ball.

\Needspace{20\baselineskip}
\begin{theorem}[Total number of Hessian queries]\label{hess}
Let $b>2$. For $p=3$ and $a\ge1$ put
\[
 P(a,b)=\left\lceil\log_2\max\{1,\log(1+b/a)\}\right\rceil,\qquad
 J(b)=1+\log(1+\log(1+b)).
\]
There is a deterministic method using at most
\begin{equation}\label{eq:up3}
 \min\{\lceil\sqrt{2b}\rceil-1,\ P(a,b)+C(1+a^{1/5})\}
\end{equation}
Hessian queries. For $p=3$, $a\ge1$ and each of the three criteria,
\begin{equation}\label{eq:3}
 Q_{3,2}(a,b)=\Theta\!\left(\max\{J(b),\min\{\sqrt b,a^{1/5}\}\}\right).
\end{equation}
For all $p\ge4$ and $a\ge0$,
\begin{equation}\label{eq:high}
 Q_{p,2}(a,b)=
 \Theta_p\!\left(\min\left\{\sqrt b,
      [b\max\{1,(a/b)^{2/(p-1)}\}]^{1/5}\right\}\right).
\end{equation}
The estimates \eqref{eq:3} and \eqref{eq:high} also hold for the round complexity if $K(d)=o(d)$.
\end{theorem}

Set $a=b=t>2$. As Table~\ref{tab:comparison} shows, the Hessian and full-order complexities have the same order for $p=3$. For $p\ge4$ their ratio $Q_{p,2}(t,t)/Q_{p,p}(t,t)$ grows as $t^{3(p-3)/[5(3p+1)]}$.

\begin{table}[htbp]
\centering
\caption{Optimal numbers of sequential queries for $a=b=t>2$, including all queries used to solve the auxiliary problems.}
\label{tab:comparison}
\begin{tabular}{@{}lcc@{}}
\toprule
Smoothness order & Hessian oracle & Full-order oracle\\
\midrule
$p=3$ & $\Theta(t^{1/5})$ & $\Theta(t^{1/5})$\\
$p\ge4$ & $\Theta_p(t^{1/5})$ & $\Theta_p(t^{2/(3p+1)})$\\
\bottomrule
\end{tabular}
\end{table}

For $p=3$ and $a\ge1$ the method in Section~\ref{sec:curv3} first takes at most $P(a,b)$ initialization steps. It then solves a sequence of auxiliary problems by adding a quadratic penalty to the objective. Within each phase, starting with the second auxiliary problem, we extrapolate the two most recent iterates to obtain the next starting point. Lemma~\ref{phase} bounds the total number of Hessian queries in a phase. For $p\ge4$, the Hessian estimate follows from the next theorem with $q=2$.

\begin{theorem}[Intermediate orders]\label{inter}
Let $a\ge0$, $b>2$ and $q\ge1$. Suppose that the smallest even integer $s$ greater than $q$ satisfies $s\le p$. Put
\[
 r=s-1,\qquad \tau=\max\{1,(a/b)^{1/(p-1)}\},\qquad
 L=b\tau^{r-1},\qquad \alpha=2/(3r+1).
\]
Define $\kappa_q(b)=1$ if $q$ is odd or $q=2$, and $\kappa_q(b)=\log(2+b)$ if $q\ge4$ is even. Then
\begin{equation}\label{eq:inter}
 c_{p,q}\min\{\sqrt b,L^\alpha\}
 \le Q_{p,q}(a,b)
 \le C_{p,q}\min\{\sqrt b,L^\alpha\kappa_q(b)\}.
\end{equation}
The same bounds hold for the round complexity if $K(d)=o(d)$.
\end{theorem}

For $q=2$ and $q=3$ we have $s=4$. Thus Hessian and third-order queries have the same complexity up to constant factors when $p\ge4$. For a fixed success probability, Corollary~\ref{poly} proves the Hessian lower bound for $T$ sequential queries in dimension $O((T+1)^{13})$.

The bounds in \eqref{eq:inter} agree up to constants for every odd $q$ with $s\le p$. For even $q\ge4$ they can differ by a logarithmic factor. If $p$ is odd and $q=p-1$, then $s=p+1$, so Theorem~\ref{inter} does not cover this case.

\subsection{Related work}
Arjevani, Shamir, and Shiff \cite[Theorems~2 and~3]{arjevani} proved a deterministic lower bound of order $a^{2/(3p+1)}$ for the full-order oracle. For $p=2$, with a global Lipschitz bound on the gradient, they obtained a lower bound of order $\min\{\sqrt b,a^{2/7}\}$. Kovalev and Gasnikov \cite{kovalev} and Carmon et al.\ \cite{carmon} gave upper bounds of order $1+a^{2/(3p+1)}$.

For randomized methods, Garg et al.\ \cite[Theorem~1 and Corollary~2 of the full version]{garg} proved a lower bound of order $a^{2/(3p+1)}/(\log a)^{2/3}$ for large $a$. They measured error relative to the minimum on a ball. They also considered parallel queries and posed the problem of determining the complexity for $q<p$. Contreras, Guzm\'an, and Mart\'inez-Rubio \cite[Theorem~26 and Appendix~E.3]{contreras} studied randomized parallel queries in general norms. In Euclidean space their lower bound gives the same exponent of $a$ up to logarithmic factors. Theorem~\ref{full} gives the dependence on both $a$ and $b$ without a logarithmic loss in the number of rounds. The functions in the proof have a global minimizer in the prescribed ball.

Nesterov \cite{tensor,superfast} developed methods based on regularized Taylor polynomials and showed how to implement a third-order step with gradients and Hessians. In \cite[Eqs.~(85), (87)--(89)]{superfast} the number of gradient evaluations in the auxiliary problems depends on the stopping tolerance and on the norms of lower derivatives at the points tested. The radius of the initial sublevel set $\{x:f(x)\le f(x_0)\}$ can be much larger than $R$. For example, take $f(x,y)=(x^2+\eta y^2)/2$ with $0<\eta<1$ and start at $(1,0)$. The minimizer is one unit away, but the initial sublevel set contains $(0,\eta^{-1/2})$.

Kamzolov and Gasnikov \cite[Theorem~2]{kamzolov} obtained the exponent $1/5$ in the dependence of the number of gradient and Hessian evaluations on $1/\varepsilon$, up to logarithmic factors. With the acceleration scheme of Carmon et al.\ \cite[Section~3.1]{carmon}, an approximate third-order step gives $O(1+a^{1/5})$ outer Hessian evaluations and requires additional gradient evaluations. Nesterov's quartic models \cite[Section~6]{quartic} also give an error of order $k^{-5}$ after $k$ outer iterations. The bound \eqref{eq:up3} includes all evaluations in the auxiliary problems. Doikov and Grapiglia \cite{doikov} study methods that approximate higher derivatives using lower ones and give dimension-dependent bounds for reducing the gradient norm below a prescribed tolerance.

For a Hessian error tolerance $\delta>0$ and $R=1$, Chen et al.\ \cite[Eq.~(17) and Corollary~4.1]{chen} obtain a bound of order $(\delta/\varepsilon)^{1/2}+a^{1/5}$ up to logarithmic factors. These factors depend on the inverse tolerance, the radius of the initial sublevel set and the initial derivative norms, among other quantities. The LongTails project \cite{longtails} considers finite sums and counts paired gradient and Hessian evaluations. Let $G$ and $H$ bound the initial gradient and Hessian norms, respectively. For one summand, $R=\varepsilon=1$ and success probability $2/3$, the stated bound is
\[
 O\big((1+a^{1/5})(1+\log(3+a+G+H))^2\big).
\]
In our setting we may take $G=H=b$ by integrating the Hessian from $x^\star$ to zero. The method of Section~\ref{sec:curv3} uses only the gradient and Hessian at each query point.

For odd $p$ and $q=p-1$, Dorn \cite{missing} studies the dependence on $b$ for small $a$ and the expected number of queries when the method can stop at random. At $p=3$ and $a=1$, the bounds in \cite{missing} and \eqref{eq:3} agree in order. The parallel lower bound in \cite{missing} and the lower bounds of Section~\ref{lower} both compare the distributions of observations under Gaussian perturbations. In Section~\ref{sec:cubiclower} a cubic perturbation gives the term $J(b)$ in \eqref{eq:3}.

\section{Acceleration with exact and approximate steps}\label{sec:acc}

The gradient method below uses the Hessian bound only on the unit ball. The higher-order method uses the global Lipschitz bound on $D^pf$. In both iterations a superscript $+$ denotes the value after one update.

\begin{lemma}\label{grad}
Suppose $\|D^2f(x)\|\le b$ for all $x\in D=B(0,1)$, where $b>0$. For every integer $k\ge1$, $k$ gradient queries suffice to attain error at most $2b/(k+1)^2$.
\end{lemma}
\begin{proof}
Following \cite{smooth}, initialize the iterates $x_0=v_0=0$ and the weight $A_0=0$. Write $x,v,A$ for their current values. Choose $h>0$ so that $bh^2=A+h$ and put $U=A+h$. At $y=(Ax+hv)/U$ query $g=\nabla f(y)$ and set
\[
 v^+=\operatorname{proj}_D(v-hg),\qquad x^+=(Ax+hv^+)/U,\qquad A^+=U .
\]
All iterates and queries lie in $D$ by projection and convexity. The quadratic upper bound for $f(x^+)$ at $y$, together with the affine lower bounds for $f(x)$ and $f(x^\star)$ at $y$, gives
\begin{align*}
 U(f(x^+)-f^\star)-A(f(x)-f^\star)
 &\le h\langle g,v^+-x^\star\rangle+\tfrac12\|v^+-v\|^2\\
 &\le\tfrac12(\|v-x^\star\|^2-\|v^+-x^\star\|^2).
\end{align*}
The second inequality follows from the optimality condition for the projection. Since $A_1=1/b$ and $\sqrt U-\sqrt A=h/(\sqrt U+\sqrt A)\ge1/(2\sqrt b)$, we have $A_k\ge(k+1)^2/(4b)$. Summing over the $k$ steps gives $A_k(f(x_k)-f^\star)\le\|x^\star\|^2/2\le1/2$.
\end{proof}

\subsection{Acceleration with a relative residual bound}
We use the damped iteration of Carmon et al.\ \cite{carmon}. Fix an integer $r\ge2$, a penalty coefficient $H>0$ and a maximum number $N\ge1$ of updates. At step $i=0,\ldots,N-1$, let $\sigma_i\in(0,1/2]$ be the relative tolerance. Given a center $y$, the inner procedure either finds a point of unit error and stops the method or returns a point $z$, its gradient $g=\nabla f(z)$ and a scalar $\lambda>0$ satisfying
\begin{equation}\label{res}
 \lambda=H\|z-y\|^{r-1},\qquad
 \|z-y+g/\lambda\|\le\sigma_i\|z-y\| .
\end{equation}
The left-hand side of the inequality is the norm of the gradient of $f(z)+H\|z-y\|^{r+1}/(r+1)$ divided by $\lambda$.

Initialize $x_0=v_0=0$, $A_0=0$ and set $k=[H^{-2}(N/4)^{r-1}]^{1/(2r+2)}$. At step $i$ write $x=x_i$, $v=v_i$ and $A=A_i$. Determine the weight $h>0$, the sum $U$, the threshold $\tau$ and the center $y$ from
\[
 h=kU^{r/(r+1)},\qquad U=A+h,\qquad
 \tau=U/h^2,\qquad y=(Ax+hv)/U .
\]
The weight is unique since $h/(A+h)^{r/(r+1)}$ increases strictly from zero to infinity. When the inner procedure returns a point satisfying \eqref{res}, set the damping factor $\delta=\min\{1,\tau/\lambda\}$ and update
\begin{equation}\label{update}
 A^+=A+\delta h,\qquad
 x^+=\frac{(1-\delta)Ax+\delta U z}{A^+},\qquad v^+=v-\delta hg .
\end{equation}

\begin{lemma}\label{acc}
If the method completes $N$ updates, then
\[
 f(x_N)-f^\star\le [2(r+1)]^{r+1}2^{r-2}H N^{-(3r+1)/2}.
\]
\end{lemma}
\begin{proof}
Define the energy $\mathcal E=A(f(x)-f^\star)+\|v-x^\star\|^2/2$. Applying convexity to the combination defining $x^+$ and using the affine lower bounds at $z$ for $f(x)$ and $f(x^\star)$ gives
\begin{align*}
 \mathcal E^+-\mathcal E
 &\le \delta U\langle g,z-y\rangle+\tfrac12\delta^2 h^2\|g\|^2\\
 &\le-\tfrac12(1-\sigma_i^2)\delta U\lambda\|z-y\|^2 .
\end{align*}
For the second inequality we squared the residual bound in \eqref{res} and used $\delta h^2\le U/\lambda$. A damped update ($\delta<1$) has $\lambda>\tau$ and $\delta\lambda=\tau$. Since $\tau=k^{-2}U^{-(r-1)/(r+1)}$,
\[
 U\tau(\tau/H)^{2/(r-1)}=4/N .
\]
Thus $\|z-y\|=(\lambda/H)^{1/(r-1)}$ and $\sigma_i\le1/2$ imply that each damped update decreases the energy by at least $3/(2N)$. There are at most $N/3$ such updates because $\mathcal E_0\le1/2$ and the energy remains nonnegative. Each remaining update has $A^+=U$ and increases $A^{1/(r+1)}$ by at least $h/[(r+1)U^{r/(r+1)}]=k/(r+1)$. Hence $A_N^{1/(r+1)}\ge Nk/[2(r+1)]$. Substitution in $f(x_N)-f^\star\le1/(2A_N)$ gives the result.
\end{proof}

\subsection{A step using derivatives through order \texorpdfstring{$p$}{p}}
For $a>0$ take $r=p$ and $H=2a/(p-1)!$. Make an order-$p$ query at $y$ and minimize over $u\in\R^d$ the regularized Taylor model
\[
 T_y(u)+\frac{H}{p+1}\|u\|^{p+1},\qquad
 T_y(u)=\sum_{j=0}^pD^jf(y)[u^j]/j!.
\]
The model tends to infinity as $\|u\|\to\infty$. Since $\|D^2f(y+u)-D^2T_y(u)\|\le a\|u\|^{p-1}/(p-1)!$, its Hessian is positive definite for $u\ne0$. Thus the minimizer is unique. For fixed $H$, bounded Taylor coefficients place all minimizers in a common compact set, so the minimizer depends continuously on the coefficients.

Write $u$ for the minimizing displacement. If $u=0$, then $\nabla f(y)=0$ and $y$ is optimal. Otherwise query at $z=y+u$. The optimality condition for the model gives
\[
 \|\nabla f(z)+H\|u\|^{p-1}u\|
 =\|\nabla f(z)-\nabla T_y(u)\|\le a\|u\|^p/p! .
\]
This proves \eqref{res} with $\sigma_i=1/2$. Each update uses at most two queries, so Lemma~\ref{acc} gives unit error in $O_p(1+a^{2/(3p+1)})$ queries.

For $a=0$ the Taylor polynomial equals $f$, so one query suffices. To select the minimizer of smallest norm on the unit ball, minimize $f(x)+\epsilon\|x\|^2$ there and let $\epsilon\downarrow0$. This limit of continuous selections is measurable.

\section{Parallel lower bound for full derivative information}\label{sec:parallel}

We construct the objective from a sum of functions of successive coordinate differences in a random orthonormal system. A cutoff makes the sum vanish at distant query points. A convex penalty preserves convexity where the cutoff varies.

Choose a nondecreasing infinitely differentiable ($C^\infty$) function $\eta:\R\to[0,1]$ equal to zero on $(-\infty,0]$ and one on $[1,\infty)$. For instance, take the distribution function of the density proportional to $\exp(-1/[t(1-t)])$ on $(0,1)$ and zero elsewhere. Define the cutoff $\chi$ and penalty $P_0$ by
\begin{equation}\label{cut}
 \chi(x)=1-\eta((\|x\|^2-4)/5),\qquad
 P_0(x)=\int_1^{\|x\|^2}\eta(t-1)\,dt .
\end{equation}
The function $P_0$ is convex, vanishes on the unit ball and has Hessian $2I$ when $\|x\|^2\ge2$. The cutoff equals one on $B(0,2)$ and zero for $\|x\|\ge3$. At each fixed order $j\ge1$, $\|D^j\chi\|$ is bounded independently of the dimension. The same holds for $\|D^jP_0\|$ when $j\ge2$. These bounds follow from the chain rule on the annuli where the derivatives of $\eta$ can be nonzero, since all derivatives of $\|x\|^2$ above order two vanish.

\begin{proposition}\label{hard}
Let $T\ge0$ be the number of rounds and $K\ge1$ the maximum number of queries per round, both integers. Set $n=T+1$ and fix $0<\delta<1$. If
\begin{equation}\label{width}
 d\ge n+18432n^3\log(4n^2K/\delta),
\end{equation}
there is a distribution on convex $C^\infty$ functions $G:\R^d\to\R$ with a global minimizer of norm one and
\[
 \sup_x\|D^2G(x)\|\le B_p n^2,\qquad
 \Lip(D^pG)\le B_p n^{(3p+1)/2},
\]
where $B_p>0$ depends only on $p$. For every randomized method making at most $K$ order-$p$ queries in each of $T$ rounds, the error is at least four with probability at least $1-\delta$ over the draw of $G$ and the independent random seed of the method.
\end{proposition}
\begin{proof}
Let $\phi(t)=\int_0^t(\eta(u+2)-1)\,du$. This smooth convex function vanishes on $[-1,\infty)$, satisfies $\phi(t)\ge-t-2$ and has bounded derivatives of every positive order. Draw orthonormal vectors $v_1,\ldots,v_n$ successively, each uniformly on the unit sphere in the orthogonal complement of the preceding vectors. For $x\in\R^d$ set $h=n^{-1/2}$, $s=8n^{3/2}$, $z_0=h$ and $z_i=\langle v_i,x\rangle$ for $1\le i\le n$. With an absolute constant $J\ge2$ to be chosen, let
\[
 F(x)=\frac2n\sum_{i=1}^n\phi(s(z_i-z_{i-1})),\qquad
 G(x)=\chi(x)F(x)+Jn^2P_0(x).
\]
Both functions are nonnegative and vanish at the unit vector $x^\star=h\sum_{i=1}^n v_i$. If $|z_n|\le h/2$, Jensen's inequality gives $F(x)\ge2\phi(s(z_n-h)/n)\ge4$. For $\|x\|\le2$ we have $G(x)\ge F(x)$, and for $\|x\|\ge2$ the penalty alone gives $G(x)\ge4$.

By Bessel's inequality the linear part of the difference map $x\mapsto(z_i-z_{i-1})_{i=1}^n$ has norm at most two. The bound $|\phi'|\le1$ and Cauchy--Schwarz give $\|DF\|\le4s/\sqrt n$ and hence $F\le Cn$ on $B(0,3)$ by integration from $x^\star$. For $2\le j\le p+1$, applying H\"older's inequality to the images of $j$ unit vectors under the linear part of the difference map gives
\[
 \|D^jF\|\le(2/n)(2s)^j\sup|\phi^{(j)}|\le C_j n^{3j/2-1}.
\]
On the annulus $2\le\|x\|\le3$ the product rule gives $\|D^2(\chi F)\|\le Cn^2$. Choose $J\ge C$ so that the Hessian $2Jn^2I$ of the penalty ensures convexity there. Elsewhere convexity follows from \eqref{cut} and convexity of $F$. Applying the product rule at orders $2$ and $p+1$ gives the asserted derivative bounds.

We use the following estimate for a vector $v$ drawn uniformly from the unit sphere of a subspace of dimension $\ell\ge2$. For any fixed $x$ with $\|x\|\le R$, where $R>0$, and any $u>0$,
\[
 \Prob\{|\langle v,x\rangle|>u\}\le2\exp(-(\ell-1)u^2/(2R^2)).
\]
For $0<u<R$ write $v$ as a standard Gaussian vector in the subspace divided by its norm. Choose coordinates so that the projection of $x$ lies on the first axis. Let $S$ be the sum of squares of the remaining Gaussian coordinates. Conditional on $S$, the event requires the absolute value of the first Gaussian coordinate to exceed $u\sqrt{S/(R^2-u^2)}$. Integrating the Gaussian tail bound gives at most $2(1-u^2/R^2)^{(\ell-1)/2}$. For $u\ge R$ the probability is zero.

In round $t=1,\ldots,T$, simulate the replies using only the first $t$ summands of $F$ and keeping the cutoff and penalty unchanged. The decision rules are defined on every simulated reply history. If the method stops early, retain its output and query zero thereafter. Conditional on the seed and $v_1,\ldots,v_{t-1}$, the simulated batch is fixed and each $v_i$ with $i\ge t$ is uniform on the unit sphere of the remaining subspace. Apply the spherical bound with $R=3$ and $u=1/(4s)$. By a union bound, the probability that $|\langle v_i,x\rangle|>1/(4s)$ for some round $t$, some simulated query $x$ of norm at most three in that round and some $i\ge t$ is at most
\[
 2nKT\exp(-(d-n)/(18432n^3)).
\]
Otherwise every omitted term at such a query has argument $s(z_i-z_{i-1})\in[-1/2,1/2]$, since its index satisfies $i>t$. Each omitted term therefore vanishes in a neighborhood of the query. At queries of norm greater than three the cutoff vanishes locally. Induction over the rounds now gives identical simulated and actual replies.

Conditional on the seed and the first $T$ vectors, the simulated output $y$ is fixed. If $\|y\|\le2$, the probability of $|\langle v_n,y\rangle|>h/2$ is at most $2\exp(-(d-n)/(32n))$. If $\|y\|>2$, then $G(y)\ge4$ regardless of $v_n$. By \eqref{width} the two exceptional probabilities sum to at most $\delta$.
\end{proof}

\begin{proof}[Proof of Theorem~\ref{full}]
The upper bounds follow from Section~\ref{sec:acc}. To rule out zero queries, take $f(x)=b\|x-u\|^2/2$ with $u$ uniform on the unit sphere. When curvature is unrestricted, choose any $b>2$. For an output $y$ independent of $u$ the expected gap is at least $b/2$. The zero vector always fails. For fixed $y\ne0$, success requires $\langle u,y/\|y\|\rangle^2\ge1-2/b$ by projection onto the line through $y$ and the origin. This squared projection has mean $1/d$, so the probability of success is at most $1/[d(1-2/b)]$. For large $d$ this is less than $\sigma$.

Now take $n$ equal to the integer part of
$\min\{(b/B_p)^{1/2},(a/B_p)^{2/(3p+1)}\}$, omitting the first term when curvature is unrestricted. If $n<2$ the preceding bound suffices. Otherwise apply Proposition~\ref{hard} with $T=n-1$, $K=K(d)$ and $\delta=\min\{\sigma/2,1/4\}$, taking $\sigma=1$ for the expected error criterion. Since $\log K(d)=o(d)$, \eqref{width} holds for sufficiently large $d$. The joint probability of success is at most $\delta$ and the expected error is at least $4(1-\delta)$. Averaging over $G$ gives a fixed objective violating the respective guarantee. For $K(d)\le d^\kappa$ with $\kappa\ge0$, substituting $d$ of order $n^3\log(2n/\delta)$ in \eqref{width} gives the stated dimension estimate for a sufficiently large constant depending only on $\kappa$.

For arbitrary deterministic rules, choose the directions successively, with $s$ and $h$ as in Proposition~\ref{hard}. Once batch $t\le T$ is fixed, choose a unit vector $v_t$ perpendicular to the preceding directions and satisfying $|\langle v_t,x\rangle|\le1/(4s)$ at every query $x$ of norm at most three in the first $t$ batches. Answer using the first $t$ summands as above. After the last batch, choose $v_n$ under the same constraints on all past queries and require also $|\langle v_n,y\rangle|\le h/2$ if the output $y$ has norm at most two. At each choice the points are fixed. The two spherical bounds in the proof of Proposition~\ref{hard} and \eqref{width} give the admissible directions positive measure on the remaining sphere. Thus the replies agree with the final objective and the error is at least four.
\end{proof}

\section{A method using Hessian queries}\label{sec:curv3}

For a differentiable convex function $F:\R^d\to\R$ and $w,x\in\R^d$, denote the first-order Taylor remainder by
\[
 D_F(w,x)=F(w)-F(x)-\langle\nabla F(x),w-x\rangle .
\]
It is nonnegative and convex in $w$. We use this remainder to estimate the cost of initializing an auxiliary problem by extrapolation.

\subsection{Bounds from convexity and third-order smoothness}
Suppose $\Lip(D^3 F)\le L$ for some $L\ge0$. Fix $x,u,v\in\R^d$ and write $B=D^2F(x)$ and $b_u=B[u,u]$. Convexity and Taylor's formula give, for every $t\in\R$,
\[
 0\le D^2F(x+tv)[u,u]\le b_u+tD^3F(x)[v,u,u]+\tfrac L2 t^2\|v\|^2\|u\|^2 .
\]
The polynomial on the right has nonpositive discriminant, and if the quadratic coefficient vanishes so does the linear coefficient. This gives the bound of \cite[Lemma~4.1]{superfast}
\begin{equation}\label{disc}
 |D^3F(x)[v,u,u]|\le\sqrt{2L}\|v\|\|u\|\sqrt{b_u}.
\end{equation}
Taylor's formula and Young's inequality now yield
\[
 \tfrac14 b_u-\tfrac7{72}L\|u\|^4\le D_F(x+u,x)
 \le\tfrac34 b_u+\tfrac7{72}L\|u\|^4 .
\]
For any $e\in\R^d$, take $u=e/3$ in the lower bound and $u=-e$ in the upper bound. Eliminating the Hessian term gives
\begin{equation}\label{opposite}
 D_F(x-e,x)\le27D_F(x+e/3,x)+\tfrac7{54}L\|e\|^4 .
\end{equation}

\begin{lemma}\label{solve}
Let $H:\R^d\to\R$ satisfy $D^2H\succeq I$ and $\Lip(D^3H)\le1$. The first inequality means that $H$ is strongly convex with parameter one. From a point $u_0$ with gap $E=H(u_0)-\min H$, a method using at most $C(1+E^{1/3})$ Hessian queries finds a point $u$ with $\|\nabla H(u)\|\le1/16$. The stopping test uses only the gradient norm.
\end{lemma}
\begin{proof}
At the current iterate $u$, initially $u_0$, query the gradient $g=\nabla H(u)$ and Hessian $B=D^2H(u)$. Return $u$ if $\|g\|\le1/16$. Otherwise choose the displacement $w\in\R^d$ that minimizes the strictly convex model
\[
 \langle g,w\rangle+\tfrac12B[w,w]+\tfrac14\|w\|^4.
\]
Write $r=\|w\|$, $\beta=B[w,w]$ and $\ell=H(u)-H(u+w)$. The optimality condition is $g+Bw=-r^2w$. Using \eqref{disc} in the Taylor bounds for the value and gradient gives
\begin{align*}
 \ell&\ge\tfrac12\beta+r^4-\tfrac{\sqrt2}6r^2\sqrt\beta-r^4/24
       \ge(\beta+r^4)/4,\\
 \|\nabla H(u+w)\|&\le\tfrac76r^3+r\sqrt{\beta/2}\le C\ell^{3/4}.
\end{align*}
Let $E_0$ and $E_1$ be the gaps at $u$ and $u+w$, respectively. Strong convexity gives $E_1\le\|\nabla H(u+w)\|^2/2\le C\ell^{3/2}$. Replace $u$ by $u+w$ and repeat. If the next test fails, the gradient bound implies that $\ell$ is bounded below by a positive constant. Then $E_0=E_1+\ell\le C\ell^{3/2}$ and
\[
 E_0^{1/3}-E_1^{1/3}\ge\ell/(3E_0^{2/3})\ge1/C .
\]
Summing over these steps and counting the last step and the successful test proves the bound.
\end{proof}

\subsection{A phase with extrapolation}
Fix an integer $N\ge1$. In one phase we minimize a convex function $F$ with $\Lip(D^3 F)\le N^5$ and a minimizer $x^\star$ in the unit ball. Write $F^\star=F(x^\star)$. The input $x_0$ satisfies $\|x_0\|\le16$ and $F(x_0)-F^\star\le2$. Set
\[
 M=8N,\qquad h=1/(2N),\qquad \lambda=N^2,\qquad
 \rho=N^{-3/2},\qquad D=\lambda\rho^2=N^{-1}=N^5\rho^4 .
\]
The phase has $M$ steps of weight $h$. Each auxiliary problem has a quadratic penalty with coefficient $\lambda/2$. We rescale displacements by $\rho$ and function values by $D$ to apply Lemma~\ref{solve} with the same tolerance at every step.

\begin{center}
\begin{minipage}{0.96\linewidth}
\hrule\medskip
\textbf{Algorithm 1. A phase of the Hessian method}\label{alg:phase}\par
\smallskip
Initialize the weight $A_0=1$ and the auxiliary iterate $v_0=0$. For $i=1,\ldots,M$ perform the following steps.
\begin{enumerate}
\setlength{\itemsep}{3pt}\setlength{\parsep}{0pt}
\item Set $A_i=A_{i-1}+h$ and choose the center $y_i=(A_{i-1}x_{i-1}+hv_{i-1})/A_i$.
\item Define the auxiliary objective $\Phi_i$ and its starting point $w_i$ by
\[
 \Phi_i(x)=F(x)+\tfrac\lambda2\|x-y_i\|^2,\qquad
 w_i=\begin{cases}x_0,&i=1,\\2x_{i-1}-x_{i-2},&i\ge2.\end{cases}
\]
\item Apply Lemma~\ref{solve} to $H_i(u)=\Phi_i(y_i+\rho u)/D$ starting at $u=(w_i-y_i)/\rho$. At its stopping point $\widehat u_i$ set $x_i=y_i+\rho\widehat u_i$.
\item Use the last reply to set $g_i=\nabla F(x_i)$ and $v_i=v_{i-1}-hg_i$.
\end{enumerate}
Return $x_M$.\par\medskip\hrule
\end{minipage}
\end{center}

One Hessian query to $F$ at $y_i+\rho u$ gives both $\nabla H_i(u)=(\rho/D)\nabla\Phi_i(y_i+\rho u)$ and $D^2H_i(u)=(\rho^2/D)D^2\Phi_i(y_i+\rho u)$. We have $D^2H_i\succeq I$ and $\Lip(D^3H_i)\le N^5\rho^4/D=1$. The stopping test in Lemma~\ref{solve} is equivalent to
\[
 \|\nabla\Phi_i(x_i)\|\le\lambda\rho/16 .
\]
Write $E_i=(\Phi_i(w_i)-\min\Phi_i)/D$ for the initial gap in the scaled problem. Lemma~\ref{solve} bounds the number of Hessian queries at step $i$ by $C(1+E_i^{1/3})$.

\begin{lemma}[Cost of a phase]\label{phase}
Algorithm~1 returns $x_M$ with $\|x_M\|\le16$ and $F(x_M)-F^\star\le1$. Moreover,
\[
 \sum_{i=1}^{8N}E_i^{1/3}\le CN .
\]
Consequently the phase uses at most $C'N$ Hessian queries.
\end{lemma}
\begin{proof}
We first bound the sum of squared displacements from the centers. This estimate controls the second differences of the iterates and hence the errors at the extrapolated points.

\paragraph{Energy estimate.}
To estimate the last extrapolation error, we add one step for the proof only. Define $A_{M+1},y_{M+1},\Phi_{M+1}$ as in Algorithm~1, take $x_{M+1}$ to be the exact minimizer of $\Phi_{M+1}$ and update $g_{M+1},v_{M+1}$ as before. For $1\le i\le M+1$ write $d_i=x_i-y_i$ for the displacement and $r_i=g_i+\lambda d_i$ for the residual, so $r_{M+1}=0$. Define the energy at $0\le i\le M+1$ by
\[
 \mathcal E_i=A_i(F(x_i)-F^\star)+\|v_i-x^\star\|^2/2 .
\]
The affine lower bounds for $F(x_{i-1})$ and $F(x^\star)$ at $x_i$ and the update of $v_i$ give
\begin{align*}
 \mathcal E_i-\mathcal E_{i-1}
 &\le A_i\langle g_i,d_i\rangle+\tfrac12h^2\|g_i\|^2\\
 &=\frac{A_i}{2\lambda}
 \left(\|r_i\|^2-\lambda^2\|d_i\|^2-(1-\lambda h^2/A_i)\|g_i\|^2\right).
\end{align*}
Here $\lambda h^2=1/4$, $1\le A_i\le11/2$ and $\mathcal E_0\le5/2$. By the stopping test, the positive residual terms sum to at most $(8N+1)(11/2)D/512<1/2$. Summing gives
\begin{equation}\label{energy}
 \mathcal E_j+\frac{\lambda}{2}\sum_{i=1}^j\|d_i\|^2+
 \frac{3}{8\lambda}\sum_{i=1}^j\|g_i\|^2\le3,\qquad 1\le j\le M+1 .
\end{equation}
In particular $\|v_i\|\le4$, and $A_M=5$ gives $F(x_M)-F^\star\le3/5$. Summing $A_i x_i=A_{i-1}x_{i-1}+hv_{i-1}+A_i d_i$ yields
\[
 \|x_j\|\le16/A_j+4+\sum_{i=1}^j\|d_i\|
 \le16/A_j+4+\sqrt{6j/\lambda}.
\]
Thus $\|x_M\|\le16$ and all $\|x_j\|$ are bounded by an absolute constant.

\paragraph{Second differences.}
For $1\le i\le M+1$ put $\theta_i=h/A_i$ and write the increment as $s_i=x_i-x_{i-1}=d_i+\theta_i(v_{i-1}-x_{i-1})$. By \eqref{energy}, $\max_i\|s_i\|\le C/N$. For $1\le t\le M$ define the second differences
\[
 \Delta_t=s_{t+1}-s_t,\qquad
 \delta_t=F(x_{t+1})-2F(x_t)+F(x_{t-1}).
\]
Subtracting successive increments gives
\[
 \Delta_t=d_{t+1}-d_t+(\theta_{t+1}-\theta_t)(v_{t-1}-x_{t-1})
                   +\theta_{t+1}(-hg_t-s_t).
\]
Squaring and summing this identity, using $|\theta_{t+1}-\theta_t|\le h^2$ and \eqref{energy}, gives the first of the bounds
\begin{equation}\label{differences}
 \sum_{t=1}^M\|\Delta_t\|^2
 \le C(\lambda^{-1}+Mh^4+h^4\lambda+Mh^2/N^2)\le C/\lambda,
 \qquad \sum_{t=1}^M|\delta_t|\le C .
\end{equation}
For the second, convexity gives $\delta_t\ge\langle g_t,\Delta_t\rangle$. By Cauchy--Schwarz the negative parts of $\delta_t$ sum to at most $C$. The signed sum telescopes to the difference between the last and first increments of $F$, and all gaps are at most three.

\paragraph{Errors at extrapolated points.}
For $1\le t<M$ put $w=w_{t+1}$ and $e_t=x_{t+2}-3x_t+2x_{t-1}=2\Delta_t+\Delta_{t+1}$. These vectors satisfy
\[
 x_t+e_t/3=\tfrac23x_{t-1}+\tfrac13x_{t+2},\qquad
 w=\tfrac12(x_t-e_t)+\tfrac12x_{t+2}.
\]
The first identity and convexity of $D_F(\cdot,x_t)$ give
\begin{align*}
 3D_F(x_t+e_t/3,x_t)
 &\le 2D_F(x_{t-1},x_t)+D_F(x_{t+2},x_t)\\
 &=2\delta_t+\delta_{t+1}-\langle g_t,e_t\rangle .
\end{align*}
By \eqref{differences}, $\sum_{t=1}^{M-1}\|e_t\|^2\le C/\lambda$. Thus \eqref{energy}, \eqref{differences} and Cauchy--Schwarz bound the sum of the right-hand sides by $C$. In particular, each of the two nonnegative remainders on the right has sum at most $C$. The second identity and \eqref{opposite} imply
\[
 D_F(w,x_t)\le\tfrac{27}2 D_F(x_t+e_t/3,x_t)
       +\tfrac12D_F(x_{t+2},x_t)+CN^5\|e_t\|^4 .
\]
Changing the expansion point to $x_{t+1}$ and using $w-x_{t+1}=-\Delta_t$ gives
\[
 D_F(w,x_{t+1})\le D_F(w,x_t)+\|g_{t+1}-g_t\|\,\|\Delta_t\| .
\]
The additional terms sum to at most $C$ by Cauchy--Schwarz. Strong convexity gives $\Phi_i(x_i)-\min\Phi_i\le\|r_i\|^2/(2\lambda)$. Expanding the quadratic penalty and applying Young's inequality to the residual term yields
\[
 DE_{t+1}\le D_F(w,x_{t+1})+\lambda\|\Delta_t\|^2+\|r_{t+1}\|^2/\lambda .
\]
For the first step, $DE_1\le2+\lambda\theta_1^2\|x_0\|^2/2\le C$. Set $e_0=0$ and $u_1=DE_1$. For $i=t+1\ge2$, let $u_i$ be the sum of the nonnegative terms in the resulting bound on $DE_i$ other than $CN^5\|e_t\|^4$. Since $\sum_{i=1}^M\|r_i\|^2/\lambda\le MD/256$ and $D=N^5\rho^4$, we obtain
\[
 \sum_{i=1}^M u_i\le C,\qquad
 E_i\le u_i/D+C(\|e_{i-1}\|/\rho)^4 .
\]
Now $\sum_{t=0}^{M-1}\|e_t\|^2/\rho^2\le C/(\lambda\rho^2)=CN$. H\"older's inequality gives
\[
 \sum_{i=1}^M E_i^{1/3}
 \le M^{2/3}\left(\sum_{i=1}^M u_i/D\right)^{1/3}
 +CM^{1/3}\left(\sum_{t=0}^{M-1}\|e_t\|^2/\rho^2\right)^{2/3}\le CN .
\]
Summing the query counts from Lemma~\ref{solve} proves the assertion.
\end{proof}

\subsection{Initialization and successive phases}
\begin{proof}[Proof of the upper bound \eqref{eq:up3}]
Take $p=3$, $a\ge1$ and define $G=f/a$. Start at $x=0$ and keep the initialization iterates in the unit ball. Given a bound $U\ge1+G(x)-G(x^\star)$, set $t=\sqrt U$. Make a Hessian query at $x$ and minimize the model
\[
 G(x)+\langle\nabla G(x),w\rangle
 +\tfrac12(1+t^{-1})D^2G(x)[w,w]+(t/36+1/24)\|w\|^4
\]
over displacements $w$ with $x+w\in B(0,1)$. Set $x^+=x+w$ at the minimizer.

The coefficients are those of Nesterov's quartic upper model \cite[Theorem~6, Eq.~(5.5)]{quartic} with parameter $\gamma=t/3$ and fourth-derivative bound one. Here $\Lip(D^3G)\le1$. By \eqref{disc} and Young's inequality the absolute error of the quadratic Taylor approximation is at most $D^2G(x)[w,w]/(2t)+(t/36+1/24)\|w\|^4$. Thus the model bounds $G(x+w)$ from above.

Put $v=x^\star-x$, so $\|v\|\le2$. The lower Taylor bound preceding \eqref{opposite}, applied at $x^\star$ with displacement $-v$, gives $D^2G(x^\star)[v,v]\le4(U-1)+56/9\le56U/9$. Adding the upper Taylor bounds for the Hessian at $x^\star\pm v$ and using convexity gives
\[
 D^2G(x)[v,v]\le 2D^2G(x^\star)[v,v]+\|v\|^4\le256U/9.
\]
At the feasible displacement $w=v$ the model exceeds $G(x^\star)$ by at most
\[
 D^2G(x)[v,v]/t+(t/18+1/12)\|v\|^4\le(276/9)\sqrt U .
\]
Hence $U^+=32\sqrt U$ bounds $1+G(x^+)-G(x^\star)$. Starting with $U_0=1+b/a$, after $j$ steps we have $U_j\le32^2 U_0^{2^{-j}}$. For $j=P(a,b)$ we have $2^{-j}\log U_0\le1$, so the gap for $f$ is at most $3072a$.

Set $m=\lceil\log_2(3072a)\rceil$. For $j=m-1,\ldots,0$, apply Lemma~\ref{phase} to $F=2^{-j}f$ with $N=\lceil(2^{-j}a)^{1/5}\rceil$, starting each phase at the previous output. The final initialization iterate has gap at most two for the first $F$. Each phase returns a point of norm at most $16$ with gap at most one for the current function. Doubling the function therefore preserves the input bounds for the next phase. Since $2^{-j}a\ge1/3072$, the phase costs sum to at most $Ca^{1/5}$ by a geometric series. The last phase attains unit error for $f$.

All model minimizers are unique and depend continuously on their input coefficients. The stopping tests are measurable. Comparing the resulting budget with the $\lceil\sqrt{2b}\rceil-1$ queries of Lemma~\ref{grad} proves \eqref{eq:up3}.
\end{proof}

The lower bound in \eqref{eq:3} follows from Theorem~\ref{full} and Proposition~\ref{prop:cubic} in Section~\ref{lower}.

\section{Upper bounds at intermediate orders}\label{sec:interup}
As in Theorem~\ref{inter}, $s\le p$ is the smallest even integer greater than $q$, $r=s-1$, $\tau=\max\{1,(a/b)^{1/(p-1)}\}$, $L=b\tau^{r-1}$ and $\alpha=2/(3r+1)$. To apply a method of order $r$, we first obtain a global bound on the Lipschitz constant of the $r$th derivative.

\begin{lemma}\label{extension}
One order-$q$ query at zero and at most one such query at each subsequent point suffice to simulate an order-$q$ oracle for a convex function $F$ with minimizer $x^\star$ and
\[
 \sup_x\|D^2F(x)\|\le C_p b,\qquad \Lip(D^r F)\le C_p L .
\]
If $F(x)-F(x^\star)\le1$, then $f(x)-f^\star\le1$.
\end{lemma}
\begin{proof}
Set $g=f-f(0)$. Integrating the Hessian bound from $x^\star$ and then the gradient bound from zero gives $\|Dg\|\le5b$ and $|g|\le20b$ on $B(0,4)$. Put $\ell=1/\tau$. For $\|x\|\le3$, $\|u\|=1$ and $0\le t\le1$, Taylor's formula and $a\ell^{p-1}\le b$ give
\[
 \left|\sum_{j=2}^pD^jg(x)[u^j](t\ell)^j/j!\right|
 \le b\ell^2/2+a\ell^{p+1}/(p+1)!\le b\ell^2.
\]
Interpolation at $t=i/p$, $0\le i\le p$, bounds each coefficient of this polynomial in $t$ by $C_pb\ell^2$ in absolute value. By polarization, the operator norm of a symmetric $j$-linear form is at most $j^j/j!$ times its maximum absolute diagonal value on the unit sphere. Indeed, for unit vectors $u_1,\ldots,u_j$ and independent uniform signs $\epsilon_1,\ldots,\epsilon_j$, expand the diagonal evaluation at $\sum_i\epsilon_i u_i$, multiply by $\prod_i\epsilon_i$ and take expectations. The surviving $j!$ terms each use every vector once. Thus $\|D^jg(x)\|\le C_p b\tau^{j-2}$ for $2\le j\le p$.

With $\chi$ and $P_0$ from \eqref{cut}, set $F=\chi g+J_p bP_0$, where $J_p\ge1$ is large enough that
$\|D^j(\chi g)\|\le J_p b\tau^{j-2}$ for $2\le j\le p$. Such a constant exists by the product rule. On $B(0,2)$ both terms of $F$ are convex. Outside this ball the penalty has Hessian $2J_p bI$, which dominates the possible negative curvature of $\chi g$. This proves convexity. The derivative estimates follow from $r+1\le p$ and $L=b\tau^{r-1}$.

Since $g(x^\star)\le0$ and $0\le\chi\le1$, we have $\chi g\ge g(x^\star)=F(x^\star)$. Outside $B(0,2)$ the penalty is at least $2J_pb>1$. Hence every point of error at most one for $F$ lies where $\chi=1$, and its error for $f$ is at most its error for $F$. The initial query gives $f(0)$. At each subsequent point the product rule determines the derivatives of $F$ from the reply for $f$.
\end{proof}

For even $q\ge4$ we have $r=q+1$. The next lemma constructs an upper model from the derivatives through order $r-1$ and bounds the number of queries needed to meet the residual condition \eqref{res}.

\begin{lemma}\label{oddsolver}
Let $r\ge3$ be odd. Suppose $F$ is convex, has a minimizer $x^\star$ in the unit ball and satisfies $\sup_x\|D^2F(x)\|\le B$ and $\Lip(D^r F)\le H$ with $H\ge1$. Then at most
$C_r H^{2/(3r+1)}\log(2+B+H)$ queries of order $r-1$ suffice for unit error.
\end{lemma}
\begin{proof}
Apply \eqref{res}--\eqref{update} to $F$ with $\sigma_i=1/(i+2)$ and the smallest positive integer $N$ for which Lemma~\ref{acc} guarantees unit error. We first bound the distance of each center from $x^\star$. The energy estimate in Lemma~\ref{acc} gives $\|v_i-x^\star\|\le1$. At a successful residual test, convexity gives $\langle g,z-x^\star\rangle\ge0$ for $g=\nabla F(z)$. Writing $e=z-y$ and $w=z-x^\star$, we obtain $\langle e,w\rangle\le\sigma_i\|e\|\,\|w\|$ from \eqref{res}. Completing the square in $\|w-e\|^2$ yields
\[
 (1-\sigma_i^2)\|z-x^\star\|^2\le\|y-x^\star\|^2 .
\]
Since $y$ and $x^+$ are convex combinations and $\prod_{i\ge0}(1-\sigma_i^2)=1/2$, induction gives $\|y-x^\star\|\le\sqrt2$ at every step.

At a center $y$ put $m=r+1$, $\Phi(x)=F(x)+H\|x-y\|^m/m$ and $U_r=1+r!$. The $m$th derivative of the penalty is $Hr!$ times the average, over all pairings of its arguments, of the products of the paired inner products. Its norm is $Hr!$, so $\Lip(D^r\Phi)\le U_rH$. Let $u$ minimize $\Phi$. Comparing $\Phi(u)$ with $\Phi(x^\star)$ gives $\|u-y\|\le\sqrt2$. For any $z$,
\[
 \Delta(z):=\Phi(z)-\Phi(u)\ge c_rH\|z-u\|^m,\qquad c_r=1/(m2^{m-1}).
\]
Indeed, the parallelogram identity and convexity of $t^{m/2}$ for $t\ge0$ give
\[
 \tfrac12\big(\|z-y\|^m+\|u-y\|^m\big)
 \ge \|(z+u)/2-y\|^m+\|(z-u)/2\|^m .
\]
Now use convexity of $F$ and $\Phi((z+u)/2)\ge\Phi(u)$.

Start the inner iteration at $z=y$ and keep $z$ in $B(y,2)$. At each query first test $\|\nabla F(z)\|\le1/4$. If this holds, return $z$, since $\|z-x^\star\|\le2+\sqrt2$ and convexity gives unit error. Otherwise test $\|\nabla\Phi(z)\|\le\sigma_i H\|z-y\|^r$. If this holds, $z\ne y$ and \eqref{res} follows with $\lambda=H\|z-y\|^{r-1}$.

If both tests fail, we form a convex upper model by maximizing over the possible degree-$r$ terms of a regularized Taylor polynomial. Write $c_j(h)=D^j\Phi(z)[h^j]/j!$ for $1\le j<r$ and set $P(h)=\sum_{j=1}^{r-1} c_j(h)$. For a homogeneous polynomial $T$ of degree $r$, including the zero polynomial, define
\[
 Q_T(h)=P(h)+T(h)+rU_rH\|h\|^m/m!,\qquad
 \mathcal T=\{T:Q_T\text{ is convex on }\R^d\}.
\]
The Hessian of the degree-$r$ Taylor polynomial differs from $D^2\Phi(z+h)$ by at most $U_rH\|h\|^{r-1}/(r-1)!$ in operator norm. The Hessian of the regularization term dominates this bound times $I$. Hence the true Taylor term $T_*(h)=D^r\Phi(z)[h^r]/r!$ belongs to $\mathcal T$. The Taylor remainder for the value gives $\Phi(z+h)-\Phi(z)\le Q_{T_*}(h)$. For every $T\in\mathcal T$, apply the supporting inequality at zero to $h$ and $-h$. Since $r$ is odd,
\begin{equation}\label{eq:completion}
 |T(h)|\le \sum_{j=2}^{r-1}|c_j(h)|+rU_rH\|h\|^m/m! .
\end{equation}
Thus $\mathcal T$ is bounded in the supremum norm on the unit sphere. It is closed, hence compact in the finite-dimensional space of homogeneous polynomials of degree $r$.

Minimize $Q(h)=\max_{T\in\mathcal T}Q_T(h)$ over $z+h\in B(y,2)$ and replace $z$ by $z+h$ at a minimizer. The order-$(r-1)$ reply determines this convex problem. The dimension of the polynomial space grows with $d$ even for fixed $r$, but the minimization requires no further queries.

To verify measurability, note that \eqref{eq:completion} bounds the coefficients of $T$ locally uniformly in the data. The graph of the feasible set $\mathcal T$ is closed. Passing to convergent subsequences of maximizers therefore gives joint upper semicontinuity of $Q$ in the data and $h$. For fixed data, $Q$ is continuous in $h$. The data for which $\mathcal T$ is nonempty form a closed set by the same local bound. Outside this set take a zero step. For feasible data select the minimizer of smallest norm by adding $\delta\|h\|^2$ to $Q$ and letting $\delta\downarrow0$. For fixed $\delta>0$ the unique minimizer is the limit of measurable approximate minimizers obtained by searching a fixed countable dense subset of $B(0,2)$ in the variable $z+h-y$.

To estimate the decrease, let $v=u-z$ and $P_*=P+T_*$. On the segment from $z$ to $u$ the value of $\Phi$ lies between $\Phi(u)$ and $\Phi(z)$. Taylor's formula and the lower bound on $\Delta(z)$ give
\[
 |P_*(tv)|\le (1+U_r/(m!c_r))\Delta(z),\qquad 0\le t\le1 .
\]
Interpolation at $t=j/r$, $0\le j\le r$, bounds $|c_j(v)|$ for $1\le j<r$ by $C_r\Delta(z)$. Convexity gives $c_1(v)\le-\Delta(z)$, and \eqref{eq:completion} bounds $|T(v)|$ by $C'_r\Delta(z)$ uniformly over $\mathcal T$. Consequently
\[
 Q(tv)\le(-t+C''_r t^2)\Delta(z).
\]
Since $u,z\in B(y,2)$, the step $tv$ is feasible. Choosing a sufficiently small fixed $t>0$ shows that each update contracts the gap by a factor strictly below one depending only on $r$.

On $B(y,2)$ the Hessian norm of $\Phi$ is at most $M=B+rH2^{r-1}$. Taylor's inequality at $u$ gives $\Delta(y)\le M$. Once $\Delta(z)\le c_rH(\sigma_i/(8M))^m$, we have $\|z-u\|\le\sigma_i/(8M)$ and hence $\|\nabla\Phi(z)\|\le\sigma_i/8$. If the gradient test fails, then $H\|z-y\|^r\ge1/8$ and the residual test succeeds. Since $i+2\le N+1=O_r(H^{2/(3r+1)})$ for $i<N$, each inner iteration reaches one of the two stopping conditions within $C_r\log(2+B+H)$ queries, including the final test. Lemma~\ref{acc} gives the claimed total.
\end{proof}

\begin{proof}[Upper bounds in Theorem~\ref{inter}]
Lemma~\ref{grad} gives the bound of order $\sqrt b$ and settles $q=1$. For odd $q\ge3$, apply the full-order method of Section~\ref{sec:acc} with $r=q$ to the function in Lemma~\ref{extension}. For $q=2$ use \eqref{eq:up3} on that function with $A=C_pL$ and $B=C_pb$ in place of $a$ and $b$. Since $B\le A$, we have $P(A,B)=0$. This gives the upper bound in \eqref{eq:high}. For even $q\ge4$ apply Lemma~\ref{oddsolver} with $r=q+1$. If $L^\alpha\le\sqrt b$, then $\log(2+b+L)\le C_r\log(2+b)$. Otherwise Lemma~\ref{grad} suffices.
\end{proof}

\section{Lower bounds at intermediate orders}\label{lower}
For a deterministic method, we can choose each new direction perpendicular to all queries made so far. For a randomized method, even a small nonzero projection onto an unknown direction may be detected in an exact reply. We add a random polynomial to the objective before the first query and bound the information about the unknown directions in successive replies. Section~\ref{sec:cubiclower} uses the same estimate to complete the proof of Theorem~\ref{hess} for $p=3$.

\subsection{A sum of functions of successive differences}
Fix a budget $T\ge1$ and set $n=T+1$. As in Theorem~\ref{inter}, $s=r+1$ is even and $q<s\le p$. Let
\[
 \lambda=\min\{\tau,n^{3/2}\},\qquad
 \omega=\lambda^{s-2}n^{1-3s/2}
       =\min\{\tau^{s-2}n^{1-3s/2},n^{-2}\}.
\]
In this section $d$ denotes the dimension of a block. Let $E$ be the orthogonal direct sum of $n$ blocks $\R^d$, so the ambient dimension is $D=nd$. Choose a unit vector $v_i$ in each block $i$. For $x\in E$ put $h=1/(2\sqrt n)$, $z_0(x)=h$ and $z_i(x)=\langle v_i,x\rangle$ for $1\le i\le n$. For an even convex function $\phi:\R\to\R$ define
\begin{equation}\label{eq:chain}
 F(x)=\lambda^{-2}\sum_{i=1}^n\phi(\lambda(z_i(x)-z_{i-1}(x))).
\end{equation}
For $a\le b$ we have $\lambda=1$ and take $\phi(t)=t^s$ everywhere. For $a>b$ choose $\phi$ smooth, equal to $t^s$ on $[-1,1]$ and quadratic on each of the tails $|t|\ge2$. For instance, set $\phi(0)=\phi'(0)=0$ and let $\phi''$ be a convex combination of $s(s-1)t^{s-2}$ and $s(s-1)$ with smooth even weights. Take the first weight equal to one on $[-1,1]$ and zero for $|t|\ge2$. Then $\phi$ is nondecreasing on the positive axis and, for $a>b$, all derivatives of orders two and above are bounded.

The point $x^\circ=h\sum_i v_i$ has norm $1/2$ and satisfies $F(x^\circ)=0$. When $|z_n(x)|\le h/2$, Jensen's inequality gives
\begin{equation}\label{chainlow}
 F(x)\ge n\lambda^{-2}\phi(\lambda h/(2n))=4^{-s}\omega ,
\end{equation}
since $\lambda h/(2n)\le1/4$. For $a>b$ the bound on the linear part of the difference map in Proposition~\ref{hard} yields $\|D^jF\|\le C_{p,s}\lambda^{j-2}$ globally for $2\le j\le p+1$. Integration from $x^\circ$ bounds $F$ and $\|\nabla F\|$ on $B(0,3)$. For $a\le b$, $F$ is a polynomial of degree at most $s$. Its Hessian is bounded on $B(0,5)$ by the same difference estimate, since $\lambda=1$ and the arguments of $\phi$ are bounded there.

For a deterministic method, write $K=K(nd)$ and take $d\ge TK+2$. Such a $d$ exists since $K(nd)=o(d)$ for fixed $n$. In the sequential case take $K=1$ and $d=T+2$. If the method stops early, retain its output and query zero thereafter. Use a sufficiently small fixed multiple of $bF$ as the objective. The derivative estimates imply admissibility, since $b\lambda^{p-1}\le a$ when $a>b$.

Once the method has chosen batch $t$, choose $v_t$ perpendicular to the block-$t$ components of all points queried through that batch. Answer the batch using only the first $t$ summands of \eqref{eq:chain}, with the prescribed scaling. Finally choose $v_n$ perpendicular to the last-block components of all queries and of the output. At every query, the argument of each omitted summand is zero, where $\phi$ and its first $q$ derivatives vanish. Thus the replies agree with those of the final objective. By \eqref{chainlow} the output has error at least $c_{p,q} b\omega$.

\subsection{Randomized queries and a fixed polynomial perturbation}
We compare two simulations of the oracle. One uses all the directions $v_i$ at every round. The other uses only $v_1,\ldots,v_t$ through round $t$, so the directions $v_t,\ldots,v_n$ are independent of the queries chosen for that round. In both simulations the method sees only its seed and the oracle replies.

\begin{proposition}\label{random}
For $0<\delta<1$ and sufficiently large $d$, there is a distribution on admissible objectives such that every randomized order-$q$ method of budget $T$ has error at least
\begin{equation}\label{interhard}
 c_{p,q} b\omega=c_{p,q}\min\{b/n^2,L/n^{(3s-2)/2}\}
\end{equation}
with probability at least $1-\delta$ over the objective and the independent seed. For fixed $T$ the same conclusion holds for $T$ rounds of at most $K=K(D)$ queries each, provided $K=o(d)$ as $d\to\infty$. When $a\le b$ the distribution is supported on polynomials of degree at most $s$.
\end{proposition}
\begin{proof}
Choose the $v_i$ independently and uniformly on the unit spheres of their blocks. We identify an $s$-linear form on $E$ with its coefficient tensor in the tensor product $E^{\otimes s}$ of $s$ copies of $E$. Use the Euclidean tensor inner product
\[
 \langle u_1\otimes\cdots\otimes u_s,w_1\otimes\cdots\otimes w_s\rangle
 =\prod_{j=1}^s\langle u_j,w_j\rangle
\]
and denote its norm by $\|\cdot\|_F$. Write $x^{\otimes s}$ for the tensor product of $s$ copies of $x$. The subspace $\Sym^s(E)$ consists of tensors invariant under permutations of their factors. Symmetrization, denoted by $\operatorname{sym}$, averages over these permutations and is the orthogonal projection onto $\Sym^s(E)$.

Fix a sufficiently small constant $\gamma_s>0$. Independently of the directions and the seed, draw $Z\in\Sym^s(E)$ with independent centered Gaussian coordinates of variance $\gamma_s^2/D$ in an orthonormal basis. Then the event
\[
 \mathcal G=\{\|Z\|_{\rm op}\le1/(s-1)\}
 \quad\text{satisfies}\quad \Prob(\mathcal G^c)\le2e^{-D}.
\]
Indeed, take a maximal set of unit vectors at pairwise distances greater than $1/(2s)$. Disjoint balls of radius $1/(4s)$ about these vectors lie in $B(0,1+1/(4s))$, so the set has at most $(1+4s)^D$ elements. By maximality it is a $1/(2s)$-net, meaning that every unit vector lies within $1/(2s)$ of a vector in the set. Approximating each argument successively bounds $\|Z\|_{\rm op}$ by twice the maximum absolute evaluation on $s$-tuples of net points. Each evaluation has variance at most $\gamma_s^2/D$ because symmetrization is an orthogonal projection. The Gaussian tail bound and a union bound give
\[
 \Prob(\mathcal G^c)\le
 2\exp\big(D[s\log(1+4s)-1/(8(s-1)^2\gamma_s^2)]\big).
\]

Put $\epsilon_s=4^{-s}/2$ and define
\[
 R_Z(x)=2\|x\|^s+\langle Z,x^{\otimes s}\rangle,\qquad
 H(x)=F(x)+\epsilon_s\omega R_Z(x).
\]
On $\mathcal G$, $\|x\|^s\le R_Z(x)\le3\|x\|^s$. The Hessian of $2\|x\|^s$ dominates $2s\|x\|^{s-2}I$, and the Hessian of the random term has norm at most $s\|x\|^{s-2}$. These estimates hold at zero with $\|x\|^0=1$ for $s=2$. Thus $R_Z$ is a convex polynomial with uniformly bounded derivatives on $B(0,5)$ for fixed $s$.

With the cutoff and penalty from \eqref{cut}, put
\[
 J(x)=\begin{cases}
 H(x),&a\le b,\\
 \chi(x)H(x)+C_sP_0(x),&a>b .
 \end{cases}
\]
For $a>b$ choose $C_s\ge1$ large enough that the Hessian of the penalty dominates the possible negative curvature of $\chi H$ on $2\le\|x\|\le3$. Elsewhere convexity follows from that of $H$ and $P_0$. We have $J(x^\circ)\le3\epsilon_s\omega/4$. If $\|x\|\ge1$, then $J(x)\ge\epsilon_s\omega$, since $P_0(x)\ge2$ for $\|x\|\ge2$ in the cutoff case. Hence $J$ attains its minimum inside the unit ball. By \eqref{chainlow},
\begin{equation}\label{eq:J}
 J(x)-\min J\ge \epsilon_s\omega/4
 \quad\text{if }\ \|x\|\ge1\ \text{or }\ |z_n(x)|\le h/2 .
\end{equation}
The Hessian norm of $J$ on $B(0,5)$ is at most $C_{p,s}$. For $a\le b$, $D^pJ$ is constant. Otherwise the product rule gives $\|D^{p+1}J\|\le C_{p,s}\lambda^{p-1}$ globally. Consequently $f=(b/C_{p,s})J$ is admissible on $\mathcal G$. We work with the unconditioned Gaussian law until the last step.

\paragraph{Observations of the polynomial.}
Complete each batch with queries at zero to obtain $T$ batches of $K$ points, retaining the original output if the method stops early. Use $K=1$ in the sequential case. The Borel decision rules are defined on all reply histories, including those generated by the simulations.

For a subspace $V\subset E$, let $V^\perp$ be its orthogonal complement and define
\[
 S(V)=(\Sym^s(V^\perp))^\perp\quad\text{in }\Sym^s(E).
\]
At $x\in V$, the value and derivatives through order $s-1$ of $x\mapsto\langle B,x^{\otimes s}\rangle$, for $B\in\Sym^s(E)$, depend only on $\Pi_{S(V)}B$. Indeed, each evaluation of these derivatives retains at least one argument equal to $x$ and hence vanishes for $B\in\Sym^s(V^\perp)$.

Let $V_t$ be the linear span of all query points through batch $t$ and put $V_0=\{0\}$. For nested subspaces $A\subseteq B$ write $B\ominus A=B\cap A^\perp$. The batch fixes the subspace $U_t=S(V_t)\ominus S(V_{t-1})$ before any reply is given. Put
\[
 w_i=v_i-v_{i-1}\ (2\le i\le n),\qquad
 B_j=\lambda^{s-2}\sum_{i=2}^j w_i^{\otimes s}\ (1\le j\le n),\qquad B_1=0 .
\]
Thus $B_j$ represents summands $2,\ldots,j$ of \eqref{eq:chain} wherever $\phi$ agrees with the monomial $t^s$.

Both simulations start with the same law of the independent seed and directions. In round $t$ they use an observation $Y_t\in U_t$ to construct the replies. Let $\mathsf P$ and $\mathsf Q$ denote their respective probability laws.
\begin{itemize}
\item Under $\mathsf P$, set $Y_t=\Pi_{U_t}(B_n+\epsilon_s\omega Z)$ using the single tensor $Z$ drawn at the start.
\item Under $\mathsf Q$, conditional on the seed, directions and previous observations, draw $Y_t$ from the Gaussian law on $U_t$ with mean $\Pi_{U_t}B_t$ and covariance $(\epsilon_s\omega\gamma_s)^2 I_{U_t}/D$, where $I_{U_t}$ is the identity on $U_t$.
\end{itemize}
In both simulations, evaluate the first $t$ summands of \eqref{eq:chain} exactly. Represent the remaining summands and the random term of the perturbation by the tensor $\sum_{j\le t}Y_j-B_t$. Add the radial term $2\epsilon_s\omega\|x\|^s$, apply the prescribed cutoff and penalty, and scale by $b/C_{p,s}$. Pass only the resulting values and derivatives through order $q$ to the method. These operations are measurable, since Gram--Schmidt in a fixed order, skipping zero residuals, gives measurable bases for the subspaces.

Under $\mathsf P$, $\sum_{j\le t}Y_j$ is the projection of $B_n+\epsilon_s\omega Z$ onto $S(V_t)$. Thus the replies are exact whenever the omitted summands equal their monomials near the query. This holds everywhere for $a\le b$. For $a>b$ the cutoff vanishes near every point of norm greater than three. At a query $x$ with $\|x\|\le3$ it suffices that
\begin{equation}\label{smallproj}
 |\langle v_i,x\rangle|\le1/(4\lambda),\qquad t\le i\le n .
\end{equation}
Indeed, every omitted argument then lies in $[-1/2,1/2]$. Under $\mathsf Q$, only $v_1,\ldots,v_{t-1}$ enter the replies preceding batch $t$. Thus $V_t$ is independent of $v_t,\ldots,v_n$ under this law.

\paragraph{Relative entropy of the two histories.}
For the comparison, let the joint history through round $t$ consist of the seed, all directions and $Y_1,\ldots,Y_t$. Write $\mathsf P_t,\mathsf Q_t$ for its laws under the two simulations. We denote expectation under a law by $\E$ with that law as subscript. For probability measures $\mu,\nu$ with $\mu$ absolutely continuous with respect to $\nu$, their relative entropy is
\[
 \operatorname{KL}(\mu\|\nu)=\int\log(d\mu/d\nu)\,d\mu .
\]
Set $H_t=\operatorname{KL}(\mathsf P_t\|\mathsf Q_t)$. The seed and directions have the same law, so $H_0=0$.

Conditional on the joint history through round $t-1$, the law of $Y_t$ under $\mathsf P$ is Gaussian on $U_t$ with mean $\Pi_{U_t}B_n$ and the same covariance as under $\mathsf Q$. Indeed, subtracting the known means under $\mathsf P$ and dividing by $\epsilon_s\omega$ recovers the previous projections of $Z$. Before observing $Y_t$, the projection of $Z$ onto $S(V_{t-1})^\perp$ has independent centered Gaussian coordinates of variance $\gamma_s^2/D$ in any orthonormal basis of this subspace fixed by the history. This holds initially by construction. Since the history determines $U_t$, revealing the projection onto $U_t$ leaves the projection onto $S(V_t)^\perp$ conditionally independent of the revealed coordinates, with the same variance per coordinate. This proves the assertion by induction.

For Gaussian laws on a common subspace with the same covariance proportional to the identity, the relative entropy is the squared distance between the means divided by twice the variance per coordinate. Factoring the joint likelihood into conditional likelihoods gives
\begin{equation}\label{eq:kl}
 H_t-H_{t-1}
 =\frac{D}{2\gamma_s^2\epsilon_s^2\omega^2}
       \E_{\mathsf P}\|\Pi_{U_t}(B_n-B_t)\|_F^2 .
\end{equation}
If $U_t=\{0\}$, both observations are zero and the increment vanishes.

In an orthonormal basis adapted to $V$, the projection onto $S(V)$ retains precisely the entries with at least one index in $V$. By symmetry, for $B\in\Sym^s(E)$,
\begin{equation}\label{eq:projection}
 \|\Pi_{S(V)}B\|_F^2\le s\|(\Pi_V\otimes I^{\otimes(s-1)})B\|_F^2 .
\end{equation}
Here a tensor product of operators acts on the corresponding factors, so the operator on the right projects only the first factor. For $B=\sum_{i>t}w_i^{\otimes s}$ the squared norm on the right before multiplication by $s$ equals
\[
 \sum_{i,j>t}\langle\Pi_V w_i,\Pi_V w_j\rangle\langle w_i,w_j\rangle^{s-1}.
\]
The matrix with entries $\langle w_i,w_j\rangle^{s-1}$ is tridiagonal with absolute row sums bounded by $2^{s-1}+2$. Hence the last display is at most $C_s\sum_{i\ge t}\|\Pi_Vv_i\|^2$. Put
\[
 X_t=d\sum_{i=t}^n\|\Pi_{V_t}v_i\|^2 .
\]
Using $U_t\subseteq S(V_t)$, $\lambda^{s-2}/\omega=n^{3s/2-1}$ and $D=nd$ in \eqref{eq:kl} yields
$H_t-H_{t-1}\le C_s n^{3s-1}\E_{\mathsf P}X_t$.

Conditional on $V_t$ under $\mathsf Q$, the directions $v_t,\ldots,v_n$ remain independent and uniform. Let $A_i$ be the diagonal block of $\Pi_{V_t}$ acting on block $i$, that is, the restriction to that block followed by projection back onto it. Then $0\preceq A_i\preceq I$ and $\sum_{i\ge t}\operatorname{tr} A_i\le\dim V_t\le Kt$, where $\operatorname{tr}$ denotes the trace. To bound the exponential moment of $X_t$, let $v$ be uniform on the unit sphere of a block and $0\preceq A\preceq I$ a fixed operator on the block. Take $R\ge0$ independent of $v$ with $R^2$ chi-squared with $d$ degrees of freedom. Since $\E R^2=d$ and $Rv$ is a standard Gaussian vector, Jensen's inequality gives
\[
 \E\exp(d\langle v,Av\rangle/4)
 \le \E\exp(\langle Rv,A(Rv)\rangle/4)
 =\det(I-A/2)^{-1/2}\le\exp(\operatorname{tr} A/2).
\]
Here $\det$ denotes the determinant. The equality follows by diagonalizing $A$, and the last bound uses $-\log(1-u/2)\le u$ for $0\le u\le1$. Applying this estimate to the $A_i$ gives $\E_{\mathsf Q}\exp(X_t/4)\le e^{Kt/2}$.

The joint history through $t-1$ determines $X_t$, since it fixes both the directions and the next batch. Nonnegativity of the relative entropy of $\mathsf P_{t-1}$ with respect to the probability measure proportional to $e^{X_t/4}\,d\mathsf Q_{t-1}$ gives
$\E_{\mathsf P}X_t/4\le H_{t-1}+\log\E_{\mathsf Q}\exp(X_t/4)$. Combining this with the bound on $H_t-H_{t-1}$ yields
\begin{equation}\label{eq:entropy}
 \E_{\mathsf P}X_t\le4H_{t-1}+2Kt,\qquad
 H_T\le KT(1+C_s n^{3s-1})^T .
\end{equation}
The second inequality follows by iterating the bound for $H_t+KT$, increasing $C_s$ if necessary. Under $\mathsf Q$ the simulated output $y$ is independent of $v_n$. Write $\operatorname{span}\{y\}$ for the subspace generated by $y$, of dimension at most one. Applying the same exponential moment and entropy bounds to this subspace gives
\[
 d\,\E_{\mathsf P}\|\Pi_{\operatorname{span}\{y\}}v_n\|^2\le4H_T+2 .
\]

\paragraph{Choice of dimension.}
A violation of \eqref{smallproj} at a point of norm at most three in batch $t$ implies $X_t>d/(144\lambda^2)$. If $\|y\|\le1$ and $|z_n(y)|>h/2$, then $\|\Pi_{\operatorname{span}\{y\}}v_n\|^2>1/(16n)$. By Markov's inequality and a union bound, the $\mathsf P$-probability of either exception is at most
\[
 \frac{144\lambda^2 T(4H_T+2KT)+16n(4H_T+2)}{d}.
\]
For fixed $n$ this tends to zero when $K=o(d)$. Choose $d$ so the bound is at most $\delta/2$ and $\Prob(\mathcal G)\ge1/2$. Condition the original tensor draw on $\mathcal G$. The exceptional probability is now at most $\delta$ and the seed remains independent. Outside the exceptional event, induction on the batches shows that the actual replies agree with those simulated under $\mathsf P$. Equation~\eqref{eq:J} gives \eqref{interhard}.
\end{proof}

\begin{corollary}[Dimension for even oracle orders]\label{poly}
Let $q\ge2$ be even in Theorem~\ref{inter}. The conclusion of Proposition~\ref{random} holds for $T$ rounds with batch size $K\ge1$ whenever the block dimension satisfies
\[
 d\ge C_s n^{3s-1}\big(Kn+\log(2/\delta)\big),\qquad n=T+1 .
\]
In particular, for sequential Hessian queries and $p\ge4$, an ambient dimension of order $n^{13}+n^{12}\log(2/\delta)$ suffices.
\end{corollary}
\begin{proof}
Here $q=s-2$ and $s\ge4$. Each evaluation of a derivative of the degree-$s$ monomial through order $q$ retains at least two copies of the query. In both simulations replace $S(V)$ by $S_2(V)$, the span of symmetrized tensor products with at least two factors in $V$. Put
\[
 W_t=V_t\ominus V_{t-1},\qquad U_t=S_2(V_t)\ominus S_2(V_{t-1}).
\]
These subspaces still suffice to reconstruct the replies. We bound the sum of the squared differences between the conditional means and use it to compare the likelihoods of the two simulations.

\paragraph{The new observations.}
In an orthonormal basis adapted to $V_{t-1}\subseteq V_t$, each entry retained by $\Pi_{U_t}$ has one index in $W_t$ and another, in a distinct position, in $V_t$. Counting ordered pairs of positions gives, for $B\in\Sym^s(E)$,
\[
 \|\Pi_{U_t}B\|_F^2\le
 s(s-1)\|(\Pi_{W_t}\otimes\Pi_{V_t}\otimes I^{\otimes(s-2)})B\|_F^2.
\]
For $B=\sum_{i>t}w_i^{\otimes s}$ the Gram matrix of the tensors $w_i^{\otimes(s-2)}$ has bounded absolute row sums. As in \eqref{eq:projection}, the right side is at most
\[
 C_s\sum_{i>t}\|\Pi_{W_t}w_i\|^2\,\|\Pi_{V_t}w_i\|^2 .
\]
Let $a_t$ be the squared distance between the conditional means divided by the variance per coordinate, and let $A$ be the sum over the rounds. Thus
\[
 a_t=\frac{D}{(\gamma_s\epsilon_s\omega)^2}
       \|\Pi_{U_t}(B_n-B_t)\|_F^2,\qquad A=\sum_{t=1}^T a_t .
\]
Set $V_n=V_T+\operatorname{span}\{y\}$, where $y$ is the simulated output, and $\xi_i=\|\Pi_{V_i}v_i\|^2$ for $1\le i\le n$. Since the $W_t$ are mutually orthogonal and $V_{i-1}\subseteq V_i$, for $2\le i\le n$ we have
\[
 \sum_{t<i}\|\Pi_{W_t}w_i\|^2\,\|\Pi_{V_t}w_i\|^2
 \le \|\Pi_{V_{i-1}}w_i\|^4
 \le 4(\xi_{i-1}+\xi_i)^2 .
\]
Summing first over $t$ and then over $i$, and using $D=nd$ and $\lambda^{s-2}/\omega=n^{3s/2-1}$, gives
\begin{equation}\label{eq:totalshift}
 A\le C_s d n^{3s-1}\left(\sum_{i=1}^n\xi_i\right)^2 .
\end{equation}

\paragraph{Projection estimates under $\mathsf Q$.}
Generate the Gaussian noise in successive rounds by projecting independent Gaussian tensors in $\Sym^s(E)$ onto $U_t$, with the prescribed variance per coordinate. Conditional on the seed, all these Gaussian tensors and $v_1,\ldots,v_{i-1}$, the space $V_i$ is fixed and $v_i$ is uniform in its block. This holds also for $i=n$, since $y$ uses only the first $T=n-1$ directions. Write $b_i$ for the trace of the compression of $\Pi_{V_i}$ to block $i$. Applying the exponential moment bound from Proposition~\ref{random} successively yields
\[
 \E_{\mathsf Q}\exp\left(\frac d4\sum_i\xi_i-\frac12\sum_i b_i\right)\le1 .
\]
Since $V_i\subseteq V_n$ and the blocks are orthogonal, $\sum_i b_i\le\dim V_n\le KT+1$. Put $u=KT+1+\log(16/\delta)$. By Markov's inequality, except on a set of $\mathsf Q$-probability at most $e^{-4u}$,
\[
 d\sum_i\xi_i\le 2(KT+1)+16u\le18u .
\]
Whenever this bound holds, \eqref{eq:totalshift} gives $A\le u$ under the stated dimension bound, for a sufficiently large $C_s$. For any query $x$ of norm at most three in batch $t$ and $i\ge t$, we have $x\in V_i$ and $|\langle v_i,x\rangle|\le3\sqrt{\xi_i}\le1/(4\lambda)$ since $\lambda^2\le n^3$. Also $|z_n(y)|\le\sqrt{\xi_n}\le h/2$ if $\|y\|\le1$. Let $\mathcal B$ be the event that \eqref{smallproj} fails at a query of norm at most three or that $\|y\|\le1$ and $|z_n(y)|>h/2$. Thus $\mathsf Q(\{A>u\}\cup\mathcal B)\le e^{-4u}$.

\paragraph{Comparison of likelihoods.}
Use the joint history of the seed, directions and observations, excluding the auxiliary Gaussian tensors used in the preceding construction. This history determines $a_t$ before $Y_t$ is drawn. Stop the comparison just before the first round $t$ for which $\sum_{j\le t}a_j>u$. Let $L_t$ denote the likelihood ratio of the conditional law of $Y_t$ under $\mathsf P$ to that under $\mathsf Q$ given the preceding history. The Gaussian formula gives conditional second moment $\exp(a_t)$ for $L_t$ under $\mathsf Q$. Thus the product $\prod_{j=1}^t\big(L_j^2\exp(-a_j)\big)$ starts at one and its conditional expectation given the preceding history equals its preceding value. It is therefore a martingale under $\mathsf Q$. At the stopping time, bounded by $T$, the sum of the observed $a_j$ is at most $u$. Hence the likelihood ratio $L_*$ of the stopped histories satisfies $\E_{\mathsf Q}L_*^2\le e^u$.

The event that the comparison stops early or reaches the end with $\mathcal B$ is determined by the stopped history. It contains $\mathcal B$ and has $\mathsf Q$-probability at most $e^{-4u}$. Cauchy--Schwarz gives
\[
 \mathsf P(\mathcal B)\le e^{u/2}e^{-2u}\le\delta/2.
\]
Conditioning on $\mathcal G$ as in Proposition~\ref{random} proves the assertion.
\end{proof}

\begin{proof}[Lower bound in Theorem~\ref{inter} and proof of \eqref{eq:high}]
Put $W=\min\{\sqrt b,L^\alpha\}$. Take $n=\lfloor cW\rfloor$ with $c>0$ depending only on $p,q$ and small enough that the lower bounds for the deterministic chain and \eqref{interhard} are at least four when $n\ge2$. This is possible since $\alpha=2/(3s-2)$. For the randomized success criterion choose $\delta=\min\{\sigma/2,1/4\}$ in Proposition~\ref{random}. For mean error take $\delta=1/4$. For $T=n-1$ fixed and ambient dimension $nd$, $K(nd)=o(d)$, so Proposition~\ref{random} applies to the parallel model as well. Averaging over the functions gives a fixed objective violating the respective guarantee. Hence the budget is at least $n$. When $n<2$ use the zero-query example from the proof of Theorem~\ref{full}. This proves the lower bound in Theorem~\ref{inter}. Setting $q=2$ gives $s=4$, $r=3$, $L=b\max\{1,(a/b)^{2/(p-1)}\}$ and completes the proof of \eqref{eq:high}.
\end{proof}

\subsection{The curvature lower bound for Hessian queries}\label{sec:cubiclower}
For $p=3$ we use a polynomial of degree four with cubic couplings between consecutive blocks. A quadratic term in each block controls the negative curvature of its coupling. The Gaussian comparison of Proposition~\ref{random} applies to the cubic part because a Hessian evaluation leaves one argument of a trilinear form fixed at the query point.

\begin{proposition}\label{prop:cubic}
For $b>2$ and all three criteria, $Q_{3,2}(1,b)\ge cJ(b)$ for an absolute constant $c>0$, where $J(b)$ is defined in Theorem~\ref{hess}. The same lower bound holds for rounds with $K(D)=o(D)$ in ambient dimension $D$.
\end{proposition}
\begin{proof}
Fix $T\ge1$ and let $n=T+1$. Let $E$ be the orthogonal direct sum of $n$ blocks of dimension $d$ and put $D=nd$. For a unit vector $v_i$ in block $i$ write $z_i(x)=\langle v_i,x\rangle$ and let $x_i$ be the corresponding block of $x$. Put
\[
 h=\frac1{2\sqrt n},\qquad x^\circ=h\sum_{i=1}^n v_i,\qquad
 \lambda_n=512n,\qquad c_n=0 .
\]
For $i=n,\ldots,1$ define successively
\begin{equation}\label{eq:cubicweights}
 c_{i-1}=\frac{\lambda_i+1/24}{h}-2c_i,\qquad
 \lambda_{i-1}=512c_{i-1}^2\quad(i>1),
\end{equation}
where the first formula also defines $c_0$ at $i=1$. The first identity makes $x^\circ$ stationary before perturbation. The second ensures convexity. Since $c_i\le\sqrt{\lambda_i/512}$ at every step and $1/h=2\sqrt n$, descending induction gives
\[
 \lambda_i\ge512n,\qquad \lambda_i\le c_{i-1}\le4\sqrt n\,\lambda_i .
\]

Let $Z$ be a symmetric trilinear form on $E$ of operator norm at most $1/2$. Define
\begin{equation}\label{eq:cubic}
\begin{aligned}
 F_Z(x)={}&\tfrac12\sum_{i=1}^n\lambda_i\|x_i\|^2
       +\tfrac1{24}\|x\|^4-h^2 c_0 z_1(x)\\
       &-\sum_{i=1}^{n-1}c_i z_i(x)^2 z_{i+1}(x)
       +\langle Z,x^{\otimes3}\rangle .
\end{aligned}
\end{equation}
Only the quartic term contributes to $D^4 F_Z$. Its fourth derivative is the average of the three products of paired inner products, so $\Lip(D^3 F_Z)=1$. At $Z=0$ the gradient in block $i$ at $x^\circ$ is
\[
 \big[h(\lambda_i+1/24)-h^2(c_{i-1}+2c_i)\big]v_i=0,
\]
since $\|x^\circ\|^2=1/4$. Thus $\|\nabla F_Z(x^\circ)\|\le3/8$.

\paragraph{Curvature and error.}
Write $r=\|x\|$. For a direction $w\in E$ let $w_i$ be its $i$th block and $u_i=\|w_i\|$. The absolute value of the second directional derivative of coupling $i$ along $w$ is at most
\[
 2c_i r u_i^2+4c_i r u_i u_{i+1}
 \le\tfrac12\lambda_i u_i^2+
       \frac{r^2}{512}(4u_i^2+16u_{i+1}^2).
\]
Here we used $ab\le a^2/4+b^2$ twice and $\lambda_i=512c_i^2$. The terms with $r^2$ sum to at most $r^2\|w\|^2/24$. The Hessian of $\|x\|^4/24$ lies between $r^2 I/6$ and $r^2 I/2$, and the perturbation Hessian has norm at most $3r\le r^2/8+18$. Consequently
\[
 D^2F_Z(x)\succeq (256n-18)I\succeq200nI,\qquad
 M_1(F_Z)\le\tfrac32\lambda_1+25(1/2+1/24)+15\le2\lambda_1.
\]
For $\ell=\|y-x^\circ\|\ge h/2$ the Hessian lower bound gives
\begin{equation}\label{eq:cubicgap}
 F_Z(y)-F_Z(x^\circ)\ge100n\ell^2-3\ell/8>4.
\end{equation}
The right side increases for $\ell\ge1/(4\sqrt n)$ and exceeds four at the left endpoint. Thus the unique minimizer has norm less than one. Every $y$ with $\|y\|\ge1$ or $|z_n(y)|\le h/2$ has error greater than four.

\paragraph{Information from a Hessian query.}
Write $K=K(nd)$, taking $K=1$ for sequential queries. For a deterministic method take $Z=0$. If the method stops early, retain its output and query zero thereafter. At round $t$ choose $v_t$ perpendicular to all block-$t$ components queried through that round. Include the linear term in every reply and only the couplings with $i<t$. Choose $v_n$ perpendicular to all queries and the output in the last block. These choices are possible for $d\ge TK+2$. Both linear forms of each omitted coupling vanish at the corresponding query, so its value, gradient and Hessian there vanish. The output $y$ satisfies $z_n(y)=0$, and \eqref{eq:cubicgap} applies.

For a randomized method take independent uniform block directions and fix a sufficiently small constant $\gamma_3>0$. Independently of the directions and the seed, draw $Z$ with independent centered Gaussian coordinates of variance $\gamma_3^2/D$ in an orthonormal basis of $\Sym^3(E)$. The net argument in Proposition~\ref{random} gives $\Prob\{\|Z\|_{\rm op}>1/2\}\le2e^{-D}$. We use the unconditioned Gaussian law until the last step.

Using the symmetrization operator from Proposition~\ref{random}, put
\[
 B_j=-\sum_{i=1}^{j-1}c_i\operatorname{sym}(v_i\otimes v_i\otimes v_{i+1}),
 \qquad 1\le j\le n .
\]
Use the subspaces $V_t,S(V_t),U_t$ of Proposition~\ref{random} with tensor order three and at most $K$ points per round. Under $\mathsf P$ take $Y_t=\Pi_{U_t}(B_n+Z)$. Under $\mathsf Q$, conditional on the preceding joint history, draw $Y_t$ from the Gaussian law on $U_t$ with mean $\Pi_{U_t}B_t$ and covariance $\gamma_3^2 I_{U_t}/D$. Compute the cubic part of each reply from $\sum_{j\le t}Y_j$ and add the remaining terms of \eqref{eq:cubic} exactly. In particular, the first direction enters the linear term only after the method has chosen the first batch. Under $\mathsf P$ every reply is exact. Under $\mathsf Q$ the query span $V_t$ is independent of $v_t,\ldots,v_n$.

For $W_t=\operatorname{span}\{v_t,\ldots,v_n\}$ we have $B_n-B_t\in W_t^{\otimes3}$. Its squared tensor norm is at most $\sum_{i=1}^{n-1}c_i^2$ by orthogonality before symmetrization. Using \eqref{eq:projection} and $X_t=d\sum_{i=t}^n\|\Pi_{V_t}v_i\|^2$ gives
\[
 \|\Pi_{U_t}(B_n-B_t)\|_F^2
 \le 3\|\Pi_{V_t}\Pi_{W_t}\|_{\rm op}^2\|B_n-B_t\|_F^2
 \le 3\Big(\sum_{i=1}^{n-1}c_i^2\Big)X_t/d .
\]
For the relative entropy $H_t$ of the two joint history laws, the conditional Gaussian calculation in \eqref{eq:kl}, now with variance $\gamma_3^2/D$ per coordinate, gives
\[
 H_t-H_{t-1}\le C_n\E_{\mathsf P}X_t,\qquad
 C_n=\frac{3n}{2\gamma_3^2}\sum_{i=1}^{n-1}c_i^2 .
\]
By the first inequality in \eqref{eq:entropy}, $\E_{\mathsf P}X_t\le4H_{t-1}+2Kt$. Hence $H_T\le C'_nK$ for a constant independent of $d$. We keep $n$ fixed as $d$ increases, since \eqref{eq:cubicweights} allows $C'_n$ to grow rapidly with $n$. Under $\mathsf Q$ the output $y$ is independent of $v_n$ since $T=n-1$. Applying the exponential moment and entropy bounds to the span of $y$ as in Proposition~\ref{random} gives
\[
 \mathsf P\{\|y\|\le1,\ |z_n(y)|>h/2\}
 \le16n\,\E_{\mathsf P}\|\Pi_{\operatorname{span}\{y\}}v_n\|^2
 \le16n(4H_T+2)/d .
\]
The bound tends to zero since $K(nd)=o(d)$. Choose $d$ sufficiently large and condition the original draw on $\|Z\|_{\rm op}\le1/2$. The probability in the last display can still be made smaller than $\min\{\sigma,1/2\}$, taking $\sigma=1$ for the mean-error criterion. By \eqref{eq:cubicgap}, averaging gives a fixed objective violating the respective guarantee.

\paragraph{Number of blocks.}
The recursion gives $\lambda_{i-1}\le8192n\lambda_i^2$ for $i>1$. Taking logarithms and iterating yields
\[
 \log(2+M_1(F_Z))\le C\,2^n\log(2n).
\]
For large $b$ take $n=\lfloor(\log_2\log b)/2\rfloor$. Then $M_1(F_Z)\le b$ and $T=n-1$ rounds fail. For bounded $b>2$ use the zero-query example in the proof of Theorem~\ref{full}.
\end{proof}

\begin{proof}[Completion of Theorem~\ref{hess}]
For $p=3$ and $a\ge1$, Proposition~\ref{prop:cubic} gives the lower bound $cJ(b)$. Since each third-order reply includes the Hessian, Theorem~\ref{full} gives the other term in \eqref{eq:3}. Both bounds apply to rounds if $K(d)=o(d)$. The upper bound follows from \eqref{eq:up3} and $P(a,b)\le CJ(b)$. For $p\ge4$ take $q=2$ in Theorem~\ref{inter}.
\end{proof}

\section{Concluding remarks}
Can one remove the factor $\log(2+b)$ in \eqref{eq:inter} for even $q\ge4$ with $q+2\le p$? For $q=2$, Lemma~\ref{phase} uses second differences of the iterates to bound the sum of the cube roots of the initial errors. An analogous estimate for the models in Lemma~\ref{oddsolver} could reduce the total number of queries.

It also remains to bound the dimension polynomially in the number of rounds for odd intermediate orders $q\ge3$. For a homogeneous polynomial of degree $s$, Corollary~\ref{poly} uses the two copies of the query point retained by the derivative of order $s-2$. The derivative of order $s-1$ retains only one.

\section*{Declarations}
The author received no funding for this work and declares no competing interests. This theoretical study uses no empirical data. OpenAI Codex assisted in developing mathematical arguments and in drafting and revising the manuscript. The author is responsible for the results and the text.

\end{document}